\documentclass[11pt]{article}
\usepackage[letterpaper,margin=1.05in]{geometry}
\usepackage{amsmath,amssymb,amsthm,microtype}
\usepackage[hidelinks]{hyperref}
\hypersetup{pdftitle={An Asymptotic Form of the Hadamard Conjecture},
 pdfauthor={Caden Young},pdfkeywords={Hadamard conjecture, partial Hadamard matrices}}
\newtheorem{theorem}{Theorem}
\newtheorem{lemma}[theorem]{Lemma}
\newcommand{\T}{^{\mathsf T}}
\newcommand{\one}{\mathbf 1}
\newcommand{\F}{\mathbb F}
\newcommand{\R}{\mathbb R}
\newcommand{\eps}{\varepsilon}
\title{An Asymptotic Form of the Hadamard Conjecture}
\author{Caden Young}
\date{}

\begin{document}
\maketitle
\begin{abstract}
For every $n$ divisible by four, we construct a partial Hadamard matrix
with $n$ columns and $n-O(n^{3/4})$ rows.
\end{abstract}

\section{Introduction}
Let $R(n)$ be the maximum number of mutually orthogonal vectors in
$\{-1,1\}^n$. The Hadamard conjecture asserts that $R(n)=n$
whenever $4\mid n$. For these lengths, de Launey and Levin
\cite[Theorem A]{DLL} deduced from \cite{DG,GS} that
$R(n)\ge n/2-O_\eps(n^{113/132+\eps})$. We prove the following.

\begin{theorem}\label{main}
There is an absolute constant $C$ such that $R(n)\ge n-Cn^{3/4}$ for
every positive multiple $n$ of four. In particular, $R(4m)/(4m)\to1$.
\end{theorem}

The difficulty is to prescribe the number of columns. If deleting $r>0$
columns from a Hadamard matrix leaves some rows mutually orthogonal,
then they are orthogonal on the deleted columns as well, so at most $r$
survive. We start below the desired order and append two blocks of columns.

Let $v_0,v_1$ be orthogonal sign columns of length $t$ and write
$Q_j=v_jv_j\T$. We seek a sign matrix $S$ of order $th$ with
\begin{equation}\label{target}
 SS\T=I_h\otimes(nI_t-s_0Q_0-s_1Q_1),
 \qquad s_0,s_1\ge N:=\frac{n}{t+2},
\end{equation}
where both $s_j$ are Hadamard orders. The diagonal gives
$th=n-s_0-s_1$, so $h\le N$. Taking $h$ rows $P_j$ of a Hadamard
matrix of order $s_j$ gives
\[
 A=[\,S\mid P_0\otimes v_0\mid P_1\otimes v_1\,],
 \qquad AA\T=nI_{th}.
\]
We will take $t\asymp n^{1/4}$ and $s_0,s_1\sim N$.

Write $n=4m$ and set
\[
 k=\lfloor(\log_2m)/64\rfloor,\qquad g=2^k,\qquad K=g^2.
\]
The following lemma reduces \eqref{target} to a sum of squares.
We prove it in Section~\ref{construction}.

\begin{lemma}\label{block}
For sufficiently large $m$, every positive $s\le4m$ with
$\nu_2(s)\ge k/2$ is a Hadamard order. If $\nu_2(m)<k/2$, there exist
nonnegative integers $d,B_0,B_1=O(g^3)$ with $d\equiv m\pmod{32K}$
and $g\mid B_1$ having the following property.

Let $R$ be an involutory permutation matrix with $Rv_j=(-1)^jv_j$.
Let $L_\nu$ be a bounded number of symmetric sign matrices of order $t$
such that $R,Q_0,Q_1$ and the $L_\nu$ commute pairwise. For any integers
$0\le l_\nu\le4m$, there is a sign matrix $S$ of order $th$ for some
$h\ge1$ such that, with $D=Q_0-2I_t$,
\begin{equation}\label{gram}
 SS\T=I_h\otimes\left(dD^2+B_0Q_0^2+B_1Q_1^2
                       +4K\sum_\nu l_\nu L_\nu^2\right).
\end{equation}
\end{lemma}

\section{Proof of Theorem~\ref{main}}
Take $m$ sufficiently large. By Lemma~\ref{block} we may assume
$\nu_2(m)<k/2$. Since $D^2=4I_t+(t-4)Q_0$ and $Q_j^2=tQ_j$, put
\[
 M=\frac{m-d}{32K},\qquad
 \rho_0=-(t-4)d-tB_0,\qquad \rho_1=-tB_1.
\]
Then $M$ is an integer and the first three terms in \eqref{gram}
sum to $4dI_t-\rho_0Q_0-\rho_1Q_1$. We must supply $n-4d=128KM$
on the orthogonal complement of $v_0,v_1$.

\paragraph{Choice of primes.}
Take a prime $P\equiv1\pmod4$ in $(m^{1/4},2m^{1/4}]$ by the prime
number theorem in arithmetic progressions. Set $t=4P$ and $\Delta=n/t^2$.
We use a prime $p$ satisfying
\begin{equation}\label{prime}
 N<p\le N+\Delta/8,\qquad p\equiv\rho_0-1\pmod{16K}.
\end{equation}
Indeed, for a power of two $q\to\infty$ and an odd residue modulo $q$,
Thorner and Zaman \cite[Corollary 3.1 and (3.2)]{TZ} give a prime in
that class in $(x-H,x]$ if $3\le H<x$ and
$H/\varphi(q)\ge x^{7/12+\eps}$ for fixed $\eps>0$ and large $x$.
The radical of $q$ is $2$, so the criterion preceding their (3.2)
excludes an exceptional zero. Here $q=16K$, $H=\Delta/8$ and
$x=N+H\asymp m^{3/4}$. Thus $H/\varphi(q)\asymp m^{15/32}$, which
suffices since $(3/4)(7/12)=7/16<15/32$. We also have
\begin{equation}\label{sizes}
 P^3=o(M),\qquad tg^3=o(\Delta),
\end{equation}
as $M\asymp m^{31/32}$, $tg^3\asymp m^{19/64}$ and $\Delta\asymp m^{1/2}$.

\paragraph{The four Walsh spaces.}
Let $f_j$ be the Walsh columns of order four, indexed by the two bits
of $0\le j\le3$ with the low bit first, and put $F_j=f_jf_j\T$.
Write $J=\one\one\T$ of order $P$. For the quadratic character $\psi$
of $\F_P$, extended by zero, the Paley matrix $U=(\psi(x-y))_{x,y\in\F_P}$
satisfies $U\T=U$, $U\one=0$ and $U^2=PI_P-J$ \cite{Paley}.
Take $v_j=f_j\otimes\one$ for $j=0,1$ and let $R$ flip the first
Walsh bit. It acts on $f_j\otimes\R^P$ by $(-1)^j$.

For each $0\le i,j\le3$ give both matrices
\[
                   F_i\otimes U\ \pm\ F_j\otimes I_P
\]
multiplicity $r_{ij}$ in \eqref{gram}. They are sign matrices by
complementary supports. Also give $F_j\otimes(J-2I_P)$ and $F_j\otimes J$
multiplicities $2u_j$ and $2z_j$, with $u_0=u_1=z_0=z_1=0$.
These matrices satisfy the commutation hypotheses of Lemma~\ref{block}.
Write $x_j,y_j$ for the row and column sums of $(r_{ij})$. Adding the
two squares for each pair cancels the mixed terms. Since $F_jf_j=4f_j$,
the contributions of all these matrices in units of $128K$ are
\begin{equation}\label{counts}
\begin{array}{c|l}
 f_j\otimes\one^\perp & Px_j+y_j+4u_j\\
 f_j\otimes\one & y_j+(P-2)^2u_j+P^2z_j .
\end{array}
\end{equation}

\paragraph{Choosing the multiplicities.}
We require the first row of \eqref{counts} to equal $M$ for all $j$,
and the second to equal $M$ for $j=2,3$. We may prescribe $x_0$ modulo
$P$. Indeed, since $\sum x_j=\sum y_j$, the first row requires
$(P+1)\sum x_j=4(M-\sum u_j)$. Set $u_2=u$ equal to the least nonnegative residue
of $M$ modulo $P+1$, $u_3=0$, and $E=4(M-u)/(P+1)$.

Choose $x_0,x_1$ in $(M/P-P,M/P]$ with $x_0$ in its prescribed class
and $x_0+x_1\equiv4M\pmod P$. Put $V=E-x_0-x_1$. Choose $x_2$ in
$(V/2-P,V/2]$ congruent to $-4u$ modulo $P$ and put $x_3=V-x_2$.
Then $P\mid x_3$ since $E\equiv4(M-u)\pmod P$. Set
\[
 y_j=M-Px_j-4u_j\quad(0\le j\le3),\qquad
 z_j=\frac{x_j-(P-4)u_j}{P}\quad(j=2,3).
\]
These integers give the required values in \eqref{counts}.
For $j=0,1$ we have $0\le y_j<P^2$. For $j=2,3$,
\[
 x_j=\frac MP-\frac{2M}{P(P+1)}+O(P),\qquad
 y_j=\frac{2M}{P+1}+O(P^2).
\]
Thus all counts are nonnegative by \eqref{sizes} and $u\le P$.
Since $\sum y_j=4M-PE-4u=E=\sum x_j$, pairing two lists with these
multiplicities gives a nonnegative integer table $(r_{ij})$.

\paragraph{The two remaining directions.}
For $j=0,1$ the shortfall in \eqref{counts} is $M-y_j=Px_j$.
As $Q_jv_j=tv_j$, giving $Q_j$ a further multiplicity $b_j$ yields
\eqref{target} with
\begin{equation}\label{width}
 s_j=32Kx_j+\rho_j-4tKb_j.
\end{equation}
Prescribe $2x_0\equiv(p+1-\rho_0)/(16K)\pmod P$, which is possible
by \eqref{prime}. Since $4tK=16KP$, we may take $s_0=p+1$ with $b_0$
integral. Take $s_1$ in $[N,N+4tK)$ congruent to $32Kx_1+\rho_1$
modulo $4tK$, so $b_1$ is integral as well.

Both widths lie in $[N,N+\Delta/4]$ for large $m$. By \eqref{sizes},
\[
 32Kx_j+\rho_j=n/t+O(d/t+KP+tg^3)=n/t+o(\Delta),
 \qquad n/t-N\sim2\Delta.
\]
Hence $b_j>0$ and $b_j=O(\Delta/(tK))$. All other multiplicities are
$O(M/P+P)$, so Lemma~\ref{block} applies. Since $4\mid\rho_0$,
$p\equiv3\pmod4$ and $s_0$ is a Paley order \cite{Paley}.
Also $g\mid B_1$ implies $g\mid s_1$, so $s_1$ is a Hadamard order by
Lemma~\ref{block}. Appending the two blocks as in Section~1 gives
$n-s_0-s_1=n-O(n^{3/4})$ orthogonal rows. Enlarging $C$ covers the
remaining lengths.\hfill$\square$

\section{Proof of Lemma~\ref{block}}\label{construction}

\paragraph{Disjoint skew matrices.}
For $f(z)=\sum_{i=0}^{a-1}\epsilon_i z^i$ with $\epsilon_i=\pm1$, call $a$ the length
of $f$ and put $f^*(z)=f(z^{-1})$. Every integer $0\le l\le4m$ is the total
length of a list of $o(k)$ sign polynomials with $\sum_f ff^*=l$,
uniformly in $l$. We recall the short argument using Golay lengths
(cf.~\cite{Mark}). Complementary pairs $f,h$ with $ff^*+hh^*=2a$
exist for $a=2^i10^j$, $i,j\ge0$, by the Golay product
construction \cite{Turyn}. For fixed $0<\eta<1$ and all large $x$,
one such $a$ lies in $[(1-\eta)x,x]$. Indeed, by irrationality of
$\log_2 10$ a finite initial segment of $j\log_2 10$ modulo one has
all circular gaps smaller than $-\log_2(1-\eta)$. Greedy subtraction
from $\lfloor l/2\rfloor$ therefore uses at most
$\log(2m)/\log(1/\eta)+O_\eta(1)$ pairs. Add one constant word for
odd $l$ and let $\eta\to0$.

For a bounded number of such lists of lengths $l_\nu$, put
$q=1+2\sum_\nu l_\nu$. Let $z$ be the cyclic shift on $2q$ coordinates with one negative wraparound, so $z^{2q}=-I$ and $z\T=z^{-1}$.
Translate the polynomials to consecutive intervals partitioning
$1,\ldots,(q-1)/2$. For each translated $f$ take
\[
                         f-f^*,\qquad z^q(f+f^*).
\]
These and $z^q$ are commuting skew-symmetric matrices. Together with
$I$ their supports partition the square, since each exponent $a$ accounts
for $\pm a,q\pm a$ modulo $2q$. All nonzero entries are signs.
The two matrices for $f$ contribute $4ff^*$ to the sum of row Grams,
so the family $\mathcal U_\nu$ from list $\nu$ satisfies
\begin{equation}\label{skew}
                  \sum_{U\in\mathcal U_\nu} UU\T=4l_\nu I.
\end{equation}

\paragraph{Binary matrices.}
Put $W=\left(\begin{smallmatrix}1&1\\1&-1\end{smallmatrix}\right)$,
$J_0=\left(\begin{smallmatrix}0&1\\-1&0\end{smallmatrix}\right)$,
$W_k=W^{\otimes k}$ and
\[
 S_j=I_{2^{k-j-1}}\otimes J_0\otimes W^{\otimes j}\quad(0\le j<k),
 \qquad C(u)=\sum_{j:\,u_j=1} S_j\quad(0\le u<g),
\]
where $u_j$ is bit $j$ of $u$, starting with the least significant.
The $S_j$ and $I_g$ partition the square by the first differing bit
from the left. The $S_j$ are skew, have Gram $2^jI$ and anticommute
with one another and with $W_k$, since $WJ_0=-J_0W$.
Thus $C(u)C(u)\T=uI$.

On any run of $4f$ bits we can construct $f+1$ pairwise anticommuting
symmetric Hadamard matrices of order $g$ commuting with $W_k$ and
anticommuting with each $S_j$ outside the run. Indeed, the proof of
\cite[Lemma 8]{Kol} gives symmetric Hadamard matrices $E=W_4,F,G$
of order $16$ with $EF=FE$, $EG=GE$ and $FG=-GF$.
Use on the run
\[
 G^{\otimes i}\otimes F\otimes E^{\otimes(f-i-1)}
 \quad(0\le i<f),\qquad G^{\otimes f},
\]
and $W$ elsewhere. Each pair has precisely one position where $F$
meets $G$.

For the first assertion of the lemma write $s=2q\,2^e$ with $q$ odd.
Use one list of length $(q-1)/2$ and adjoin $z^q$ to its family
$\mathcal U$. As $e\ge k/2-1$ and $|\mathcal U|=o(k)$, the preceding
construction on $4\lfloor e/4\rfloor$ of the $e$ bits gives distinct
matrices $H_U$ of order $2^e$. Then
\[
                 I_{2q}\otimes W_e+\sum_{U\in\mathcal U}U\otimes H_U
\]
is a Hadamard matrix of order $s$ by \eqref{skew} and anticommutation.

\paragraph{The residue of $m$.}
Suppose $v=\nu_2(m)<k/2$ and write $m=gw+r$, $0\le r<g$.
Let $c$ be the least nonnegative residue of $w$ modulo $2^{v+2}$. Split the bit
positions $v+2,\ldots,k-1$ into two consecutive runs as evenly as possible,
one each for $c_0,c_1$. Give $c_0$ the lower positions unused by $c$.
Then $c,c_0,c_1$ have disjoint bits summing to $g-1$, and each $c_b$
has a run of at least $k/4-2$ ones.

Choose $0\le\ell<8g$ with $r\ell\equiv(w-c)/4\pmod{8g}$, possible
since $\gcd(r,8g)=2^v$ divides $(w-c)/4$. Set
\begin{equation}\label{residue}
 \begin{aligned}
 d&=(1+4\ell g)r+gc,\\
 B_0&=(1+4\ell g)(g-r)+gc_0+K,\qquad B_1=gc_1 .
 \end{aligned}
\end{equation}
These are $O(g^3)$, $g\mid B_1$ and $32K\mid m-d=g(w-c-4\ell r)$.

\paragraph{The block matrix.}
The real algebra generated by $I_t,R,Q_0,Q_1$ and the $L_\nu$
is commutative and consists of symmetric matrices. We take Kronecker
products over this algebra, expanding entries as $t\times t$ blocks
at the end. Array transposition therefore agrees with ordinary
transposition after expansion.

Use lists of lengths $\ell$ and $l_\nu$, with families $\mathcal U_*$ and
$\mathcal U_\nu$ as in \eqref{skew}. Put $q=1+2(\ell+\sum_\nu l_\nu)$
and $h=2qK$. Define
\[
 \begin{aligned}
 A&=C(r), & B&=I_g+C(g-1-r), & T&=AD+BQ_0,\\
 X&=C(c), & X_b&=C(c_b), & Y&=XD+X_0Q_0+X_1Q_1 .
 \end{aligned}
\]
For $b=0,1$ use a run of ones in $c_{1-b}$ to obtain pairwise
anticommuting matrices $H_U^b$ as above, one for every skew shift $U$
including $z^q$. This is possible since there are $o(k)$ shifts.
Each $H_U^b$ anticommutes with $X$ and $X_b$. Put
\[
 e_b=\tfrac12(I_t+(-1)^bR),\qquad H_U=H_U^0e_0+H_U^1e_1 .
\]
The $e_b$ are complementary projections with $e_bQ_j=\delta_{bj}Q_j$.
Hence $H_U^2=gI$, distinct $H_U$ anticommute, and $H_UY=-YH_U$.
Each entry of $H_U$ is one of $\pm I_t,\pm R$.

Set $Z=I_g\otimes T+Y\otimes W_k$ and form
\begin{equation}\label{array}
 S=I_{2q}\otimes Z+\sum_U U\otimes H_U\otimes V_U,\qquad
 V_U=\begin{cases}
 T& U\in\mathcal U_*,\\
 W_kQ_0& U=z^q,\\
 W_kL_\nu& U\in\mathcal U_\nu .
 \end{cases}
\end{equation}
Here scalar multiplication by an algebra element is entrywise.
The supports of $A,B$ partition the square, and those of $X,X_0,X_1$
partition its off-diagonal entries. Thus each entry of $Z$ is a signed
copy of $D,Q_0$ or $Q_1$. The remaining blocks are sign matrices as well,
since the entries of $H_U$ act by signed row permutations and the
shifts partition the remaining support.

Put
\[
 \alpha=rD^2+(g-r)Q_0^2,\qquad
 \beta=cD^2+c_0Q_0^2+c_1Q_1^2 .
\]
The binary identities give $TT\T=\alpha I$, $YY\T=\beta I$ and
$TW_k\T$ symmetric. Since $Y$ is skew, $ZZ\T=(\alpha+g\beta)I$.
All mixed terms in the Gram matrix of \eqref{array} cancel. Indeed,
\[
 Z(H_U\otimes V_U)\T
    =H_U\otimes TV_U\T+YH_U\otimes W_kV_U\T
\]
is symmetric, while $U$ is skew. For distinct $U,U'$ the products
$U(U')\T$ and $V_UV_{U'}\T$ are symmetric, while $H_UH_{U'}$ is skew.
Thus by \eqref{skew} the expanded Gram matrix is
\[
 SS\T=I_h\otimes\left((1+4\ell g)\alpha+g\beta+KQ_0^2+
                                  4K\sum_\nu l_\nu L_\nu^2\right).
\]
Substitution of \eqref{residue} gives \eqref{gram}.\hfill$\square$

\paragraph{Acknowledgment.}
OpenAI's ChatGPT and Codex were used to develop the construction and
proofs and to draft the manuscript.

\end{document}